\documentclass{amsart}
\usepackage[margin=1.2in]{geometry}
\usepackage{amsmath,amsthm,amssymb,amsfonts}
\usepackage{xcolor}
\usepackage{mathrsfs}
\usepackage{verbatim}
\usepackage{float}
\usepackage{graphicx}
\usepackage{tikz-cd}
\usepackage{marvosym}
\usepackage{hyperref}
\hypersetup{
    colorlinks=true,
    }
\usepackage[capitalize]{cleveref}
\usepackage[shortlabels]{enumitem}

\newcommand{\Z}{\mathbb{Z}}
\newcommand{\R}{\mathbb{R}}

\newcommand{\C}{\mathbb{C}}
\newcommand{\CP}{\mathbb{CP}}
\newcommand{\Ss}{\mathcal S}
\newcommand{\HH}{\mathbb H}
\DeclareMathOperator{\Mod}{Mod}
\DeclareMathOperator{\Diff}{Diff}
\DeclareMathOperator{\Homeo}{Homeo}
\DeclareMathOperator{\Id}{Id}

\DeclareMathOperator{\crit}{Crit}
\DeclareMathOperator{\rank}{rank}
\DeclareMathOperator{\Bl}{Bl}
\DeclareMathOperator{\hol}{hol}
\DeclareMathOperator{\tf}{tf}
\theoremstyle{theorem}
\newtheorem{thm}{Theorem}

\newtheorem{thm2}{Theorem}[section]
\newtheorem{cor}[thm]{Corollary}
\newtheorem{prop}[thm]{Proposition}
\newtheorem{lem}[thm2]{Lemma}

\newtheorem{question}[thm2]{Question}

\crefname{thm}{theorem}{theorems}

\theoremstyle{definition}

\newtheorem{example}[thm2]{Example}

\theoremstyle{remark}
\newtheorem{rmk}[thm2]{Remark}

\begin{document}

\title{Finiteness of sections of Lefschetz fibrations with $b_2^+ = 1$}
\author{Seraphina Eun Bi Lee}
\address{Department of Mathematics, Harvard University}
\email{slee@math.harvard.edu}
\author{Carlos A. Serv\'an}
\address{Department of Mathematics, University of Michigan}
\email{cservan@umich.edu}

\begin{abstract}
We prove that nontrivial Lefschetz fibrations $\pi: X^4 \to S^2$ of genus $g \geq 2$ admit only finitely many homology classes of smooth sections $s: S^2 \to X^4$ if $b_2^+(X) = 1$. Examples include blowups of the classical Lefschetz pencils of curves of degree $d \geq 4$ in $\CP^2$. In contrast, there are many known Lefschetz fibrations $\pi: X^4 \to S^2$ with $b_2^+(X) \geq 2$ that have infinitely many smooth sections up to homology. We also study the number of smooth sections up to \emph{section}-isotopy, or isotopies through sections. We exhibit Lefschetz fibrations with only finitely many sections up to homology but with infinitely many sections up to section-isotopy.
\end{abstract}

\maketitle
\section{Introduction}

A Lefschetz fibration $\pi:X^4 \to S^2$ on a symplectic
4-manifold $X$ is a natural source of embedded \emph{spheres} in $X$,
namely the \emph{(smooth) sections} $s:S^2 \to X$ of $\pi$. In fact, when $\pi$ is nontrivial, work of Smith and Stipsicz~\cite{smith,stipsicz-indec} shows that any sphere obtained in this way is \emph{negative}, i.e. it has negative self-intersection.
Originally
discovered by Lefschetz by slicing
varieties with hyperplanes, Lefschetz fibrations were shown to be intimately tied to
symplectic manifolds by Donaldson~\cite{donaldson} and Gompf~\cite{gompf-symp}---up to blowing-up any symplectic manifold admits
such a fibration and the total space of a nontrivial Lefschetz fibration is symplectic.

Recording only
the homology classes of (the image of) sections singles out the subset
\[ \Ss_\pi := \{[s(S^2)] : s:S^2 \to X \text{ is a section of }\pi\} \subset H_2(X,\Z).\]
A natural question is then to study the \emph{size} of $\Ss_\pi$. In the setting  of nontrivial, holomorphic Lefschetz fibrations $\pi:X \to \CP^1$,
the \emph{Arakelov--Parshin rigidity theorem}~\cite{arakelov, parshin} implies that if the genus of the fibration
is at least $2$ then the set of \emph{holomorphic} sections
is finite.\footnote{Finiteness of holomorphic sections was originally shown by Manin~\cite{manin} and Grauert~\cite{grauert} in their resolution of the Geometric Mordell Conjecture; also see McMullen's survey~\cite{mcmullen} for more details.} In particular the set $\Ss_\pi^{\hol} \subset \Ss_\pi$ coming from holomorphic
sections is finite. As Lefschetz fibrations sit between the symplectic and holomorphic categories,
one might have hoped for such finiteness behavior to persist into the symplectic setting.
Nonetheless, our previous work~\cite{LS-sections} shows that this is not the case.
Even more, we found abundant
examples of
fibrations for which $\mathcal S_\pi$ is infinite.
This in turn raised the following question (a weakening of the \emph{existence} question for sections~\cite[Problem 2.22]{K3}).

\begin{question}[cf. \mbox{\cite[Question 1.7]{LS-sections}}]\label{question:finiteness}
  Do there exist nontrivial genus-$g\geq 2$ Lefschetz fibrations $\pi:X^4 \to S^2$ for which $\Ss_\pi$ is finite? If so, is there an effective bound on $\# \Ss_\pi$?
\end{question}

In this note we answer this in the affirmative, and in fact give a homological condition on $X$ for which this is always
the case \emph{irrespective} of the fibration structure.

\begin{thm}\label{thm:finite_sections}
  Suppose $b_2^+(X) = 1$ and $g \geq 2$. Then for any genus-$g$ Lefschetz fibration $\pi:X^4 \to S^2$,
  the set $\Ss_\pi$ is finite.
\end{thm}

Refining the proof of Theorem \ref{thm:finite_sections} gives an effective bound for the cardinality $\#\Ss_\pi$.

\begin{cor}\label{cor:effective-bound}
Suppose $b_2^+(X) = 1$ and $g \geq 2$. Then for any genus-$g$ Lefschetz fibration $\pi: X^4 \to S^2$,
\[
  \# \Ss_\pi \leq \#\mathrm{Tors}(H_2(X, \Z)) \cdot \left(2 \sqrt{R(g, \chi(X), b_2(X))} + 1\right)^{b_2(X) - 2}
\]
where
\[
  R(g, \chi(X), b_2(X)) = (2g-2)^2((\chi(X)+4g- 5) (4g^2-4g) - 8g - 2\chi(X) +3b_2(X)+2)
\]
and where $\#\mathrm{Tors}(H_2(X, \Z))$ denotes the size of the torsion subgroup of $H_2(X, \Z)$.
\end{cor}
Although the bound of Corollary \ref{cor:effective-bound} is far from tight, it has the feature that it holds independently of the fibration structure of $\pi$ and only depends on the genus $g$ of the Lefschetz fibration and the algebraic topology invariants $\chi(X)$ and $H_2(X, \Z)$ of $X$.

In the case that $X$ is simply connected, Theorem \ref{thm:finite_sections} and Corollary \ref{cor:effective-bound} together answer \cite[Question 1.7]{LS-sections} affirmatively. We emphasize the finiteness portion of the answer below.
\begin{cor}\label{cor:simply_connected}
  Suppose $b_2^+(X) = 1$ and $X$ is simply connected. Any genus-$g\geq 2$ Lefschetz fibration $\pi:X^4 \to S^2$ admits
  at most finitely many homotopy classes of sections.
\end{cor}

An important intermediate result towards the proof of Theorem~\ref{thm:finite_sections} is the following lemma, which
gives a bound on the negativity of the spheres in $\Ss_\pi$. We emphasize that Lemma \ref{lem:bounded} applies to $4$-manifolds $X$ with arbitrary $b_2^+(X)$.

\begin{lem}[Boundedness]\label{lem:bounded}
  Let $\pi:X \to S^2$ be a nontrivial genus $g \geq 2$ Lefschetz fibration. Any smooth section
  $s:S^2 \to X$ of $\pi$ satisfies:

  \[  -\chi(X) + 2(2-2g)< [s(S^2)] \cdot [s(S^2)] \leq -1 .\]
\end{lem}

Our main tools for proving Theorem \ref{thm:finite_sections} include the Gompf--Thurston construction of symplectic forms and hyperbolic geometry. We prove finiteness of $\Ss_\pi$ in Theorem \ref{thm:finite_sections} by making an injection of $\Ss_\pi$ (mod torsion) into a closed Euclidean ball whose radius is bounded using Lemma \ref{lem:bounded}, realizing $\Ss_\pi$ as a discrete subset of a compact ball. We obtain the effective bound in Corollary \ref{cor:effective-bound} by upper-bounding the number of lattice points in this compact ball. The injection into the closed Euclidean ball is constructed using the intersection form of $X$ and the first Chern class of a Gompf--Thurston symplectic form. Hyperbolic geometry is used to prove Lemma \ref{lem:bounded}, in the style of Smith \cite{smith}, to lower-bound self-intersections of sections using an action of $\Mod(\Sigma_{g,1})$ on $\partial \mathbb H^2$. See Section \ref{sec:main_theo}.

\begin{rmk}[Negative spheres] Lemma~\ref{lem:bounded} shows that if there is an upper bound on the genus of a fibration on $X$, then large enough
  negative spheres \emph{cannot} come from sections. The question of how negative the self-intersections of arbitrary embedded spheres can be is open; for example, see \cite[Conjecture 1.3]{stipsicz-szabo}.
  To our knowledge, there are no known general upper bounds
  for the genus of a fibration on a fixed total space, and in turn no general lower bounds for the self-intersection of sections of Lefschetz fibrations on $X$ that only depend on $X$.
\end{rmk}

\medskip \noindent \textbf{Examples.} Lefschetz fibrations on manifolds with $b_2^+(X) = 1$ are abundant. Examples include
the Matsumoto--Cadavid--Korkmaz Lefschetz fibrations
on (blowups of) ruled surfaces~\cite{matsumoto,cadavid,korkmaz}, and the fibrations on the surgered manifolds $E(1)_K$ obtained by applying the \emph{knot-surgery} operation
developed by Fintushel--Stern \cite{fintushel-stern1} on the elliptic surface $E(1)$ via any fibered knot $K$~\cite[Theorem 6.2]{fintushel-stern2}. As a corollary we find,
\begin{cor}\label{cor:finite_sections_existence}
For any $g\geq 2$, there exists a nontrivial genus-g Lefschetz fibration $\pi:X^4 \to S^2$ for which $\Ss_\pi$ is finite.
\end{cor}

A classical family of examples of fibrations with $b_2^{+}(X)=1$ is given by the pencils of curves of degree $d$ in $\CP^{2}$.
\begin{cor}\label{cor:pencils}
  For any $d \geq 4$, let $\pi_d: \Bl_{\{b_1, \dots, b_{d^2}\}} \CP^2 \to \CP^1$ be the blowup of a Lefschetz pencil of degree-$d$ curves in $\CP^2$ at its base points. The Lefschetz fibration $\pi_d: \Bl_{\{b_1, \dots, b_{d^2}\}} \CP^2 \to \CP^1$ of genus $\binom{d-1}{2}$ has only finitely many homotopy classes of sections.
\end{cor}

\medskip \noindent \textbf{On the $b_2^+ = 1$ assumption.} \Cref{thm:finite_sections} shows
that $b_2^+(X) \geq 2$ is a necessary condition for $\Ss_\pi$ to be infinite. One may wonder
to what extent it is also a \emph{sufficient} condition. In ~\cite[Theorem 2.1]{LS-sections}
we discovered a flexible criterion for $\Ss_\pi$ to be infinite, if $\Ss_\pi$ is nonempty.
The criterion is most easily applicable to the case of \emph{decomposable} fibrations.
Recall that a pair of fibration and section $(\pi:X\to S^2,s:S^2 \to X)$ is called
\emph{decomposable} if it is obtained as a fiber sum
\[ (\pi,s) = (\pi_1\#_{F,\psi}\pi_2:M\#_{F,\psi} N \to S^2,s_1\#_{F,\psi}s_2:S^2 \to M\#_{F,\psi} N)\]
of two pairs $(\pi_1, s_1)$ and $(\pi_2, s_2)$ of nontrivial Lefschetz fibrations $\pi_i$ and a section $s_i$. We find the following.

\begin{cor}[Corollary of \cite{LS-sections}]\label{thm:explore_b2+}
  Let $\pi:X\to S^2$ be a genus $g\geq 2$ Lefschetz fibration
  with a section $s:S^2 \to X$ and $b_2^+(X) > 1$. Suppose
  that
  \[ (\pi:X \to S^2,s:S^2 \to X) = (\pi_1\#_{F,\psi}\pi_2:M\#_{F,\psi}N  \to S^2,s_1\#_{F,\psi}s_2:S^2\to M\#_{F,\psi}N)\] is decomposable. The set $\Ss_\pi$ is infinite in the following cases:
  \begin{enumerate}
    \item $\pi_1= \pi_2$ and $\psi = \Id$\label{item:cor3-3}.
    \item Assuming\footnote{See Remark \ref{rmk:extension-old} for how to remove this assumption.} that both $H_1(M,\Z)$ and $H_{1}(N,\Z)$ are torsion-free and either

      \begin{enumerate}
  \item $b_2^+(M) = b_2^+(N) =1$, or \label{item:cor3-1}
  \item $b_1(M) + b_1(N) < 2g$.\label{item:cor3-2}
  \end{enumerate}
  \end{enumerate}
\end{cor}
\begin{rmk}
    Note that up to applying a sequence of Luttinger surgeries, any decomposable $(\pi,s)$ \emph{always} admits infinitely many homologically
    distinct sections.
  \end{rmk}

One is then tempted to ask the following.
\begin{question}\label{question:1toinf}
  Suppose $b_2^+(X) \geq 2$. Let $\pi:X \to S^2$ be a genus $g\geq 2$ Lefschetz fibration admitting at least one section.
  Is it true that $\# \Ss_\pi= \infty$?
\end{question}

\begin{rmk}
In the above question we are \emph{assuming} that the fibration admits
at least one section. This assumption is essential, as Baykur--Hamada \cite{BH-no-sections} recently found examples of Lefschetz fibrations of genus $7$ and of genus $9$ admitting \emph{no sections} and whose total spaces have $b_2^+ > 1$.
\end{rmk}

\noindent \textbf{On isotopy classes of sections.} Observe that if $X$ is simply connected then $\Ss_\pi$ is in bijection with the set of \emph{homotopy} classes of sections of $\pi:X \to S^2$ by the Hurewicz theorem. A natural follow-up question
to Theorem \ref{thm:finite_sections} is
\begin{question}
  Does there exist a nontrivial genus $g\geq 2$ Lefschetz fibration $\pi:X \to S^2$
  admitting at least one and at most finitely many \emph{isotopy} classes of sections?
\end{question}

In full generality this question is out of reach for our current tools.
 Nonetheless,
the following special case is more
approachable. Call two sections \emph{section-isotopic} if they are related by an isotopy
$s_t:S^2 \to X$ where $s_t$ is a section for all $t$. An adaptation of \cite[Theorem 2.1 and Proposition 7.7]{LS-sections}
gives us a way to explore the number of section-isotopy classes.

\begin{prop}\label{prop:infty-section-isotopic} Any decomposable pair $(\pi:X \to S^2,s:S^2 \to X)$
  admits infinitely many section-isotopy classes of sections.
\end{prop}

Note that Proposition \ref{prop:infty-section-isotopic} applies independently of $b_2^+(X)$. In particular,
applying it to the decomposable examples described in Section \ref{sec:examples} shows the following.
\begin{cor}
  For every $g \geq 2$ there exists a Lefschetz fibration $\pi:X \to S^2$ of genus $2g$ for which $\Ss_\pi$ is finite that admits infinitely many section-isotopy classes of sections.
\end{cor}

\medskip \noindent \emph{Organization.} In Section \ref{sec:background} we
review the background on Lefschetz fibrations needed for the rest of the paper.
Section \ref{sec:main_theo} provides the proofs of Theorem \ref{thm:finite_sections} and Corollary \ref{cor:effective-bound}.
In Section \ref{sec:examples} we describe explicit examples of Lefschetz fibrations
of any $g \geq 2$ with $b_2^+=1$ and thus show Corollary \ref{cor:finite_sections_existence}.
Section \ref{sec:closing} uses the results of \cite{LS-sections} to address
Corollary \ref{thm:explore_b2+}.
Finally, Section \ref{sec:isotopies} contains results about section-isotopic sections and
in particular provides a proof of Proposition \ref{prop:infty-section-isotopic}.

\medskip \noindent \emph{AI Statement.} Claude Opus 5.5 was used to proofread and check a completed draft of this paper, and led to some minor edits improving the exposition and clarity. Otherwise, no AI was used in the preparation of this paper.

\medskip \noindent \emph{Acknowledgments.} We are grateful to Benson Farb for his guidance and support, as well as his generosity in sharing his time and knowledge, while the authors were graduate students at the start of this project. We also thank İnanç Baykur for some suggestions that improved the exposition of this paper, and for encouraging the authors to release these results. We are also grateful to Baykur for suggesting the proof strategy of Corollary \ref{cor:effective-bound} after reading an earlier draft of this paper, and to Linus Setiabrata for explaining the argument of Lemma~\ref{lem:integer-point-counts} to us. The first-named author is also grateful to Peter Kronheimer for many insightful conversations around $4$-manifolds and Lefschetz fibrations. The second-named author would like to thank Ino Loukidou for many insightful conversations about hyperbolic geometry.

\section{Background}\label{sec:background}
This section introduces notation and reviews the material on Lefschetz fibrations needed for the rest of the paper. For more
details one can consult~\cite[Chap 8]{gompf-stipsicz}.
\subsection{Lefschetz fibrations, sections and fiber sums}
  A Lefschetz fibration $\pi:X^4 \to S^2$ from a closed, oriented and smooth $4$-manifold $X$ is a smooth map satisfying the following conditions.
  \begin{enumerate}
  \item $\pi$ is a submersion outside a finite set of critical points.
  \item
    Near each critical point $p$ and $\pi(p)$, there exist orientation preserving coordinates $U \subset \C^2$ and $V \subset \C$ so
    that $\pi$ is given by
    \[ (z,w) \mapsto zw. \]
  \end{enumerate}
  If $\pi$ has at least one critical point it is called \emph{nontrivial}. Unless stated otherwise
  we always assume that this is the case.
  Furthermore, we add the following two conditions to $\pi$:
  \begin{enumerate}[start=3]
  \item $\pi$ is injective on its set of critical points.\label{cond:3}
    \item There are no $(-1)$-spheres contained in the fibers of $\pi$.\label{cond:4}
  \end{enumerate}
  \cref{cond:3} can be achieved by perturbing $\pi$ and \Cref{cond:4} (which can be
  achieved by blowing-down) is usually referred to in the literature as saying that $\pi$
  is \emph{relatively minimal}.
  A \emph{regular fiber} of $\pi$ is the preimage of any regular value of $\pi$.
  The \emph{genus} of the fibration is defined to be the genus of any regular fiber.
  The fibration structure naturally gives an orientation to each
  regular fiber $F$, and the class $[F] \in H_2(X,\Z)$ represents
  such orientation.

  A \emph{(smooth) section} of $\pi:X \to S^2$ is a smooth map $s:S^2 \to X$ so that $\pi \circ s = \Id$.
  In particular, $s(S^2)$ does not meet any critical points and
  \[ Q_X([s(S^2)], [F]) = 1 \]
  where $Q_X:H_2(X,\Z) \times H_2(X,\Z) \to \Z$ denotes the algebraic intersection pairing.

  Given two pairs of Lefschetz fibrations $\pi_1:M \to S^2$ and $\pi_2:N \to S^2$ with
  sections $s_1:S^2 \to M$ and $s_2:S^2 \to N$, the following is an operation to build
  a new fibration using the data from $\pi_1$ and $\pi_2$. Pick a regular point $b \in S^2$ for
  both $\pi_1$ and $\pi_2$, and
  let $\nu_1$ and $\nu_2$ be disk neighborhoods of $b$ over which $\pi_1$ and respectively
  $\pi_2$ are trivial. Consider an orientation-reversing fiberwise diffeomorphism $\psi:(M|_{\partial \nu_1},s_1|_{\partial \nu_1}) \to
  (N|_{\partial \nu_2}, s_2|_{\partial \nu_2})$
  which is orientation preserving on fibers. The \emph{fiber-sum} $\pi_1\#_{F,\psi}\pi_2$ of $\pi_1$ and $\pi_2$ is defined
  to be the fibration induced by $\pi_1$ and $\pi_2$ on the space
  \[ M\#_{F,\psi}N := M - M|_{\nu_1} \cup_{\psi} N - N|_{\nu_2}.\]
  When the genus of the fiber is at least 2, such a map $\psi$ is determined up to isotopy by its restriction to $\pi_1^{-1}(b) \to \pi_2^{-1}(b)$, and we will often specify $\psi$ by an element of $\Diff^+(\Sigma_g)$, with respect to some identifications of $\pi_1^{-1}(b)$ and $\pi_2^{-1}(b)$ with $\Sigma_g$.

  Additionally, $s_1$ and $s_2$ induce a section $s_1\#_{F,\psi}s_2$ of $\pi_1\#_{F,\psi}\pi_2$. We
  say that a pair $(\pi, s)$ of a Lefschetz fibration $\pi$ and a section $s$ is \emph{decomposable} if it is obtained by a fiber sum of nontrival Lefschetz fibrations.
  
  \subsection{Monodromy, factorizations and self-intersections}\label{subsec:monodromy}
  Let $q_1,\ldots,q_r$ be the critical values of $\pi:X \to S^2$.
  The choice of a regular value $b$ of $\pi$ and
  an orientation preserving diffeomorphism
  $\Phi_b:\Sigma_g \to \pi^{-1}(b)$ determines an antihomomorphism
  \[ \rho_\pi:\pi_1(S^2 - \{q_1,\ldots, q_r\},b) \to \Mod(\Sigma_g)\]
  to the \emph{mapping class group} $\Mod(\Sigma_g):= \pi_0(\Diff^+(\Sigma_g))$ called
  a \emph{monodromy representation} \cite[p. 291]{gompf-stipsicz}. For a loop $\gamma:[0,1]\to S^2 - \{q_1,\ldots, q_r\}$
  the monodromy $\rho_\pi([\gamma])$ is determined as follows. Consider the pullback bundle $\gamma^*\pi:\gamma^*X \to [0,1]$
  and a trivialization $\Psi:[0,1] \times \Sigma_g \to \gamma^*X$
  such that $\Psi_0 = \Phi_b$. Then, $\rho_\pi([\gamma]) = [\Phi_b^{-1} \Psi_1] \in \Mod(\Sigma_g)$.

  In the case that $\pi$ admits a section $s:S^2 \to X$, an analogous construction gives the monodromy
  representation
  \[ \rho_{(\pi,s)}:\pi_1(S^2 - \{q_1,\ldots, q_r\},b) \to \Mod(\Sigma_g,p) \]
  where $\Phi_b(p) = s(b)$ and where $\Mod(\Sigma_g, p)$ denotes the mapping class group of $\Sigma_g$ with the marked point $p$. We often denote this group by $\Mod(\Sigma_{g,1})$ when there is no ambiguity about the choice of point $p$.

\begin{figure}
    \includegraphics[width=0.7\textwidth]{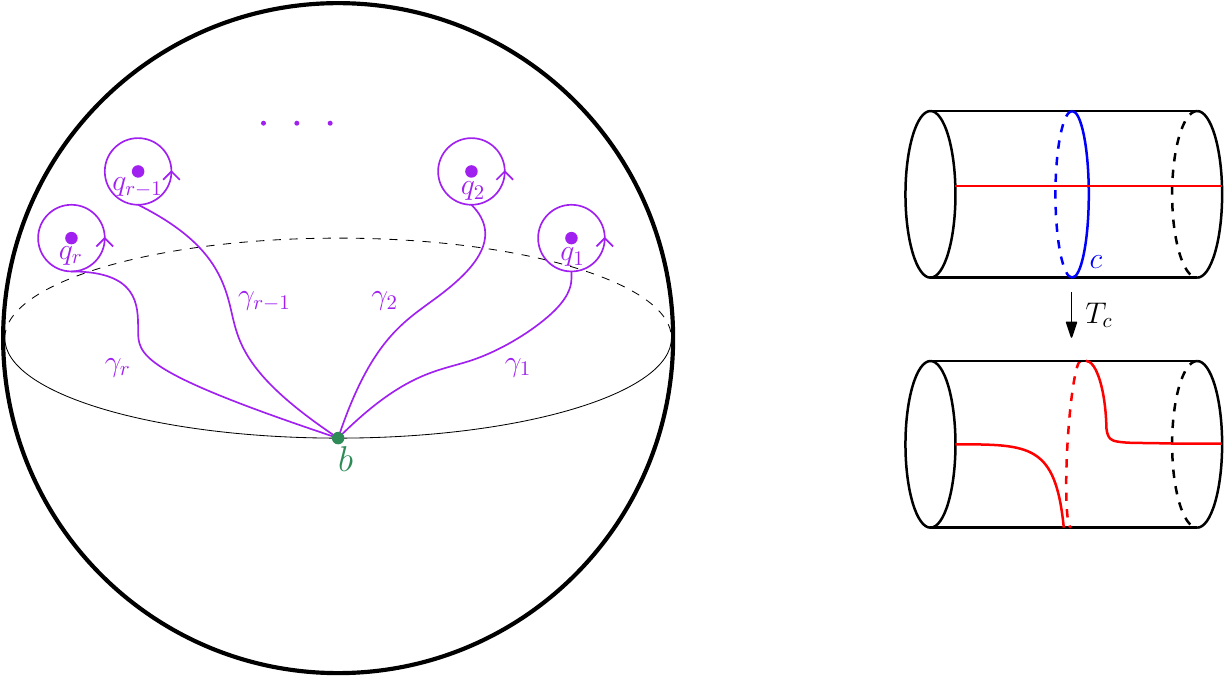}
  \caption{Left: Hurwitz generators for $\pi_1(S^2 - \{q_1,\ldots, q_r\}, b)$. Right: A right-handed Dehn twist}
  \label{fig:figure-genpi1}
\end{figure}

  Choose a set of generators $\gamma_1,\ldots, \gamma_r$
  for $\pi_1(S^2 - \{q_1,\ldots,q_r\}, b)$ given
  by connecting $b$ to a small counter-clockwise loop around each $q_i$ and
  arranged around $b$ in counter-clockwise fashion, as depicted in \Cref{fig:figure-genpi1}. Such generators are called
  \emph{Hurwitz generators}. By Picard--Lefschetz theory (see e.g. \cite[pp 146-148]{ACG}) the monodromy $\rho_{(\pi,s)}([\gamma_i])$ around any such loop
  is given by a \emph{right-handed Dehn twist} $T_{\ell_i}$. The isotopy class $\ell_i$ is called
  a \emph{vanishing cycle}. It follows that a choice of identification $\Phi_b:(\Sigma_g,p) \to (\pi^{-1}(b),s(b))$ and Hurwitz generators
  determines a \emph{monodromy factorization}

  \begin{equation} \label{eqn:section-mon}
  T_{\ell_r} \ldots T_{\ell_1} = 1 \in \Mod(\Sigma_g,p).
  \end{equation}

Denote by $\Mod(\Sigma_g^1)$ the mapping class group of a genus-$g$ surface with one boundary
component. By removing a little disk around $p$ disjoint from all the vanishing cycles, the monodromy factorization (\ref{eqn:section-mon}) lifts to a factorization
\[ T_{\ell_r} \ldots T_{\ell_1} =  T_d^k \in \Mod(\Sigma_g^1) \]
for some $k \in \Z$, where $T_d$ is the right-handed Dehn twist along the boundary component. The self-intersection
of the section $s$ is then given by $-k$ (see for example~\cite{smith}). A reason for this is as follows. A point $q$
in a small enough neighborhood $D_p$ of $p$ defines\footnote{
  Split $S^2 = D \cup D_{\crit}$ where
  $D_{\crit}$ is a disk containing all critical values. For a map $\phi:\Sigma_g \to \Sigma_g$, denote
  by $M_\phi$ its mapping torus. We can define $s_q$ over $D_{\crit}$
  so that it is disjoint from $s$ and so that it is given by the \emph{constant}
  path $S^1 \times q$ over $X|_{\partial D_{\crit}} \cong M_{T_d^k}$. To extend $s_q$ over the trivial disk $D$ consider an isomorphism
  \[(M_{T_d^k},p) \cong (S^1 \times \Sigma_g,p)\]
  given by an isotopy $\varphi_t$ with $\varphi_0 = \Id$ and $\varphi_1= T_d^k$ supported in a disk around $p$.
  The extension is then given by radially interpolating between the path traced by $s_q$ and a chosen fixed point in the disk.}
a push-off $s_q$ of the section $s:S^2 \to X$,
intersecting $s$ transversely. The self-intersection pairing is then given by
the winding number of the path $\gamma(t):=\varphi_t(q) \subseteq D_p$
with respect to $p$,
where $\varphi_t$ is a suitable homotopy between $T_d^k\to \Id$ fixing $p$, e.g. we can take
a radially shrinking homotopy.


\section{Proof of main theorem}\label{sec:main_theo}
This section contains the proof of Theorem \ref{thm:finite_sections}. To start,
denote the torsion-free part $H_2(X, \Z)/\mathrm{Tors}$ of $H_2(X,\Z)$
by $H_2(X)_{\tf}$. The proof
of Theorem \ref{thm:finite_sections} relies on Lemma~\ref{lem:bounded} and the following result on $H_2(X)_{\tf}$
which singles out a special class in $H_2(X)_{\tf}$ associated to a Lefschetz fibration structure on $X$. In what follows, let $[a] \cdot [b]$ denote the intersection pairing $Q_{X}([a],[b])$ for $[a],[b] \in H_2(X)_{\tf}$.

\begin{lem}[First Chern class]\label{lem:first_chern}
  Let $\pi:X \to S^2$ be a genus $g \geq 2$ Lefschetz fibration.
  Denote by $F \in H_2(X)_{\tf}$ the class of a regular
  fiber.
  There exists a class $c \in H_2(X)_{\tf}$ satisfying the following
  \begin{enumerate}
    \item
      $c \cdot F = 2-2g .$
    \item
      For any section $s:S^2 \to X$
      \[c \cdot [s(S^2)] = 2 + [s(S^2)]\cdot[s(S^2)] .\]
    \item $c \cdot c = 2\chi(X) + 3\sigma(X)$.
    \end{enumerate}

\end{lem}
\begin{proof}
  Recall that by the Gompf--Thurston construction, there exists a symplectic form $\omega$ on $X$ such that any regular fiber is a symplectic
  subsurface~\cite[Theorem 10.2.18 and Proposition 10.2.20]{gompf-stipsicz}. In fact,
  given any section $s:S^2 \to X$ we can refine the construction of $\omega$
  to find a symplectic form $\omega(s)$ for which $s$ is symplectic. The proof of Lemma \ref{lem:first_chern}
  relies on showing that the forms $\{\omega(s)\}$ for varying $s$ fit into a one parameter
  family of forms $t\mapsto \omega_t$.

  \medskip \noindent \emph{Step 1: Symplectic forms compatible with sections.}
  Let $\omega_{S^2}$ be the standard symplectic form on $S^2$.
  Then, for any section $s:S^2 \to X$
  the form $\pi^*\omega_{S^2}$ is symplectic along $s$.
  In particular, by compactness and the local behavior of $\omega$ near the critical points \cite[Exercise 10.2.21]{gompf-stipsicz}, there is an $\epsilon_s > 0 $ small enough such that
  \[ \omega_t = t \omega + \pi^*\omega_{S^2} \]
  is symplectic for all $0< t < \epsilon_s$ and for which both $s(S^2)$ and any regular fiber are symplectic subsurfaces (cf. \cite[Prop. 10.2.20]{gompf-stipsicz}).

  \medskip \noindent \emph{Step 2: First Chern class.} By the adjunction formula and the fact that a surface is symplectic in $(X, \omega_t)$ if and only if it is pseudo-holomorphic for some almost complex structure compatible with $\omega_t$ \cite[p. 389]{gompf-stipsicz},
  we find
  \[ \langle c_1(\omega_t),F \rangle = 2 - 2g, \qquad \langle c_1(\omega_t), [s(S^2)] \rangle =
    2 + [s(S^2)] \cdot [s(S^2)] \]
    for any $\omega_t$ with $t < \epsilon_s$. The identity $c_1(\omega_t)^2 = 3 \sigma(X) + 2\chi(X)$ holds for any symplectic form \cite[Theorem 1.4.15]{gompf-stipsicz}, and so the Poincar\'e dual of $c_1(\omega_t)$ satisfies the three desired properties, for each $t > 0$ small enough.

  Note that for any $t_1,t_2 \ll 1$, the symplectic forms $\omega_{t_1}$ and $\omega_{t_2}$ are homotopic, i.e. $\omega_{t_1}$ and $\omega_{t_2}$ are connected by a path of symplectic forms (for $r \in [0, 1]$)
  \[
    (rt_1 + (1-r)t_2)\omega + \pi^*\omega_{S^2}.
  \]
Thus, the first Chern class satisfies
\[
  c_1(\omega_{t_1}) = c_1(\omega_{t_2}) = C
\]
for all $t_1, t_2 \ll 1$. For any section $s: S^2 \to X$, let $\omega(s) = \omega_t$ for some $0 < t < \epsilon_s$ small enough. Since $C = c_1(\omega(s))$ for any section $s: S^2 \to X$,
Lemma \ref{lem:first_chern} now follows by taking $c = PD(C) \in H_2(X)_{\tf}$.
\end{proof}

We will see in the proof of Theorem~\ref{thm:finite_sections} that Lemmas \ref{lem:first_chern} and \ref{lem:bounded} together imply the finiteness of $\mathcal S_\pi$. In order to extract the effective bound of Corollary \ref{cor:effective-bound}, we need to state and prove one more lemma, regarding counts of integer points bounded by certain ellipsoids.

\begin{lem}\label{lem:integer-point-counts}
Let $Q: \Z^n \times \Z^n \to \Z$ be any positive-definite symmetric bilinear form. For any $R > 0$,
\[
  \# \{v \in \Z^n : Q(v,v) \leq R\} \, \leq \, (2 \sqrt R + 1)^n.
\]
\end{lem}

With Lemmas~\ref{lem:first_chern}, \ref{lem:bounded}, and \ref{lem:integer-point-counts} in hand, we can proceed with the proof of Theorem~\ref{thm:finite_sections} and Corollary~\ref{cor:effective-bound}. We
postpone the proof of Lemma~\ref{lem:bounded} to Subsection~\ref{sec:hyperbolic}, and the proof of Lemma~\ref{lem:integer-point-counts} to Subsection~\ref{sec:integer-points}.

\begin{proof}[{Proofs of Theorem \ref{thm:finite_sections} and Corollary \ref{cor:effective-bound}}]
  Let $c \in H_2(X)_{\tf}$ be the class obtained by Lemma \ref{lem:first_chern}.
  Consider the set $\Ss_\pi$ of homology classes of sections $s:S^2 \to X$ of $\pi$. Stratify $\Ss_\pi$ by self-intersection:
  \[ \Ss_A := \{s \in \Ss_\pi : s \cdot s = A \}. \]

 We first want to show that the set $\Ss_A$ is finite. Since the torsion subgroup of $H_2(X, \Z)$ is finite, it is enough to show that the image $\overline{\Ss_A} \subset H_2(X)_{\tf}$ of $\Ss_A$ in $H_2(X)_{\tf}$ is finite.

  Observe that there exist $\alpha,\beta,\gamma \in \Z$ with $\alpha \not=0$
  so that the map

  \begin{equation*}
    \begin{aligned}
      f_A: \overline{\Ss_A} &\to \Z\{F,c\}^\perp \\
      s &\mapsto \alpha s + \beta F + \gamma c
    \end{aligned}
  \end{equation*}
  is a well-defined injection, where $\Z\{F, c\}^\perp$ denotes the orthogonal complement of $\Z\{F, c\}$ in $H_2(X)_{\tf}$ with respect to the intersection pairing $Q_X$. Indeed, take
  \[
    \alpha = (2g-2)^2, \qquad \beta = (2g-2)(2 + A) + c \cdot c, \qquad \gamma = 2g-2.
  \]

  Furthermore, the self-intersection
  \[ f_A(s) \cdot f_A(s) = f_A(s) \cdot (\alpha s) = \alpha(\alpha A + \beta + \gamma (2 + A)) = \delta_A\]
  is \emph{independent} of $s$. Thus,
  \[
    f_A: \overline{\Ss_A} \hookrightarrow \{ v \in \Z\{F,c\}^\perp : v \cdot v = \delta_A \}.
  \]
  Finally, note that the intersection form $Q_X$ restricted to $\Z\{F,c\}$ is given by the matrix (with respect to the $\Z$-basis $(F, c)$)
  \[ Q_X|_{\Z\{F,c\}} = \begin{pmatrix} 0 & 2-2g\\ 2-2g & c \cdot c \end{pmatrix} \]
  which has negative determinant. In particular the signature of $Q_X|_{\Z\{F,c\}}$ is $(1,1)$. It follows that
  $Q_X|_{\Z\{F,c\}^\perp}$ is \emph{negative definite} because $b_2^+(X) = 1$.
  Now the set $f_A(\overline{\Ss_A})$ is a subset of the \emph{lattice} $\Z\{F,c\}^\perp$ contained in the sphere of radius $\sqrt{\lvert \delta_A\rvert}$ in a (negative-definite)
  Euclidean space $\R\{F, c\}^\perp \subseteq H_2(X, \R)$. Thus, by compactness of this sphere, $f_A(\overline{\Ss_A})$ is \emph{finite}.

  Having shown that $\overline{\Ss_{A}}$ (and hence $\Ss_A$) is finite, Theorem~\ref{thm:finite_sections} now follows since by Lemma~\ref{lem:bounded} the self-intersection of sections is bounded above
  and below, and so there are only finitely many $A \in \Z$ for which $\Ss_A$ is nonempty.

  We now prove Corollary~\ref{cor:effective-bound} by bounding the cardinalities of the images of $f_A$ more carefully using Lemma~\ref{lem:integer-point-counts}. More precisely, Lemma~\ref{lem:bounded} shows that $\Ss_A$ is nonempty only if $-\chi(X) + 2(2-2g) < A \leq -1$. Observe that for each such $A$,
  \[
    \delta_A = \alpha(\alpha A + \beta + \gamma (2 + A))=  (2g-2)^2(A (4g^2-4g) + 8g-8 + c \cdot c) \leq 0.
  \]
  Since $\delta_A$ is a strictly increasing function in $A  \in [-\chi(X) + 2(2-2g) +1, -1]$, the maximum value of $\lvert \delta_A \rvert$ is
  \begin{align*}
    \max_{A \in [-\chi(X) + 2(2-2g) +1, -1]} \lvert \delta_A \rvert &= \lvert\delta_{-\chi(X) + 2(2-2g) +1}\rvert = R(g, \chi(X), b_2(X))
  \end{align*}
  where the last equality uses the fact that $c \cdot c = 2\chi(X) + 3\sigma(X)$ by Lemma~\ref{lem:first_chern} and that $\sigma(X) = 2- b_2(X)$ because $b_2^+(X) = 1$. (Recall that $R(g, \chi(X), b_2(X))$ is defined in the statement of Corollary~\ref{cor:effective-bound}.)

  Let $\overline{\Ss_\pi}$ denote the image of $\Ss_\pi$ in $H_2(X)_{\tf}$. Assembling the functions $f_A$ for all $-1 \geq A \geq -\chi(X) + 2(2-2g)+1$ defines an injective function
  \begin{align*}
    f: \overline{\Ss_\pi} &\hookrightarrow\{v \in \Z\{F, c\}^\perp : -(v \cdot v) \leq R(g, \chi(X), b_2(X))\} \\
    s &\mapsto f_{s \cdot s}(s).
  \end{align*}
  Let $Q = -Q_X|_{\Z\{F, c\}^\perp}$, and observe that $Q$ is a positive-definite, integral, symmetric bilinear form on $\Z\{F, c\}^\perp$. Since $\Z\{F, c\}^\perp$ has rank $b_2(X) - 2$ as a free abelian group, Lemma \ref{lem:integer-point-counts} implies that
  \[
    \# \overline{\Ss_\pi} \leq \left(2\sqrt{R(g, \chi(X), b_2(X))}+1\right)^{b_2(X)-2}.
  \]
  Finally, noting that $\# \Ss_\pi \leq \left(\#\overline{\Ss_\pi}\right) \cdot (\# \mathrm{Tors}(H_2(X, \Z)))$ proves Corollary \ref{cor:effective-bound}.
\end{proof}

\subsection{Self-intersection of sections and hyperbolic geometry}\label{sec:hyperbolic}
The goal of this subsection is to prove Lemma~\ref{lem:bounded}. The proof relies on the embedding
\[
  \partial: \Mod(\Sigma_{g,1}) \hookrightarrow \Homeo^+(S^1)
\]
for $g \geq 2$, originally studied by Nielsen in his approach to the classification of mapping classes~\cite[Section 5.5.4]{farb-margalit}.
The idea is as follows: by picking a hyperbolic metric on $\Sigma_g$, a diffeomorphism $\phi:\Sigma_g \to \Sigma_g$ fixing a point $p$ lifts to a $\phi_*$-equivariant\footnote{This means that $\tilde{\phi}(\gamma\cdot x) = \phi_*(\gamma)\cdot \tilde{\phi}(x)$ for any $\gamma \in \pi_1(\Sigma_g,p)$ and $x \in \HH^2$, and where $\phi_*:\pi_1(\Sigma_g,p) \to \pi_1(\Sigma_g,p)$ is the isomorphism induced by $\phi$.} \emph{quasi-isometry} $\tilde{\phi}:\HH^2 \to \HH^2$ fixing a lift $\tilde{p}$ of $p$. In particular, $\tilde{\phi}$ extends to a homeomorphism
$\overline{\HH^2} \to \overline{\HH^2} $~\cite[Chapter 8]{farb-margalit} and so there is an induced homeomorphism
\[ \partial \phi: S^1 \cong \partial \HH^2 \to \partial \HH^2 \cong S^1 .\]
By compactness of $\Sigma_g$, the map $\phi \mapsto \partial \phi$ descends
to a map $\partial:\Mod(\Sigma_{g,1}) \to \Homeo^+(S^1)$.

The next result, which appears in ~\cite{smith}, describes $\partial T_a$. Due to its
importance to the proof of Lemma \ref{lem:bounded}, we sketch the argument.

\begin{lem}[see e.g. Smith~{\cite[Prop. 2.1]{smith}}]\label{lem:twist-infty} Let $T_a \in \Mod(\Sigma_{g,1})$ be a right-handed Dehn twist. Then $\partial T_a$ has
  a nonempty set of fixed points and
   moves every other point clockwise.
\end{lem}

\begin{rmk} Note that this description of $\partial T_a$ is invariant under conjugation
  by any orientation-preserving homeomorphism of $S^1$.
  \end{rmk}
  \begin{proof}[Proof sketch]
    The setup is as follows. Pick a hyperbolic metric $\pi_{\HH^2}:\HH^2 \to \Sigma_g$ and let $\alpha$ be the geodesic representative of $a$.
    Working in the disk-model of $\HH^2$, we can assume that $\pi_{\HH^2}(0) = p \in \Sigma_g$ and so $(p,0)$ is our chosen
    pair of fixed point and lift.
    Let $A$ be the union of all lifts of $\alpha$ to $\HH^2$, and denote
    by $K_0$ the connected component of the complement of $A$ containing $0$.
    One can show that
    \[
      \pi_{\HH^2}|_{K_0}:K_0 \to \Sigma_g - \alpha.
    \]
    is a model for the universal covering of the connected component of $\Sigma_g - \alpha$
    containing $p$. In fact,
    this remains true after cutting out a small enough neighborhood of $\alpha$ and $\partial K_0$.
    Thus, we can choose a lift $\widetilde{T_{\alpha}}$ of $T_{\alpha}$ acting trivially on the complement
    in $K_0$ of a small neighborhood of its boundary $\partial K_0$ (which is
    comprised of lifts of $\alpha$).

    The above allows for a description of the action
    of $\widetilde{T_{\alpha}}$ on the geodesic ray $\delta_{q}$ connecting
    $0$ to a point $q \in \partial \HH^2$. Indeed, if any such $\delta_{q}$ is completely contained in $K_0$, then
    $\partial T_a(q) = q$. In particular, $\partial T_a$ fixes all endpoints of lifts $\tilde{\alpha} \subset \partial K_0$.
    On the other hand, if $\delta_q$ crosses $\partial K_0$ the following happens. Let $g_{\widetilde{\alpha}}$
    be the hyperbolic translation along $\tilde{\alpha}$ moving points to the right an
    amount $\ell(\alpha)$ which equals the length of $\alpha$.  Denote
    by $[0,w]$ the segment of $\delta_q$ crossing $\tilde{\alpha}$ but no other lift of $\alpha$ and
    so that $\pi_{\HH^2}(w)$ is not contained in the support of $T_{\alpha}$.
    Due to properties of path-lifting, $\widetilde{T_{\alpha}}([0,w])$
     starts
    with a segment of $\delta_q$ until it meets
    the support of $\widetilde{T_{\alpha}}$, then `turns right' until it meets a point on the ray $g_{\widetilde{\alpha}}(\delta_q)$
    and then proceeds along such ray. Proceeding recursively, this description happens at any crossing point between $\delta_q$ and
    a lift of $\alpha$: the segment around the crossing point with
    a new lift $\tilde{\alpha}'$
    proceeds along a lift $\delta'_q = h(\delta_q)$ then turns right until it meets the translate $h\circ g_{\tilde{\alpha}'} \circ h^{-1}(\delta'_q)$. The map $h$ is the composition, in reverse order, of the hyperbolic translates along the previous crossings. See Figure \ref{fig:twist-inf} for a
    schematic highlighting two consecutive crossings.
    Since the endpoints of such lifts of $\alpha$ are \emph{nested} within each other, it
    follows that $\partial T_a(q)$ moves to the right of $q$. Indeed, note that if there is only one crossing then $\partial T_a(q)$ coincides
    with $\partial g_{\tilde{\alpha}}(q)$ so the claim is immediate. Suppose then that there is more than one crossing,
    say $\delta_q$ crosses at least $\tilde{\alpha}$ and $\tilde{\alpha}'$. By the nesting condition of the lifts, it follows
    that $\widetilde{T_\alpha}(\delta_q)$ is contained in the half-plane
    determined by $\tilde{\alpha}'':=g_{\tilde{\alpha}}(\tilde{\alpha}')$.
    In particular $\partial T_a(q)$ is contained within the endpoints  $\tilde{\alpha}''_{\pm \infty}$.
    To conclude, note that $\tilde{\alpha}''_{\pm \infty} = \partial g_{\tilde{\alpha}}(\tilde{\alpha}'_{\pm \infty})$ do not link with the endpoints $\tilde{\alpha}'_{\pm \infty}$ and  $\partial g_{\tilde{\alpha}}$ moves $\tilde{\alpha}'_{\pm \infty}$ to the right.
    \begin{figure}[h]
      \includegraphics[width = 0.8\textwidth]{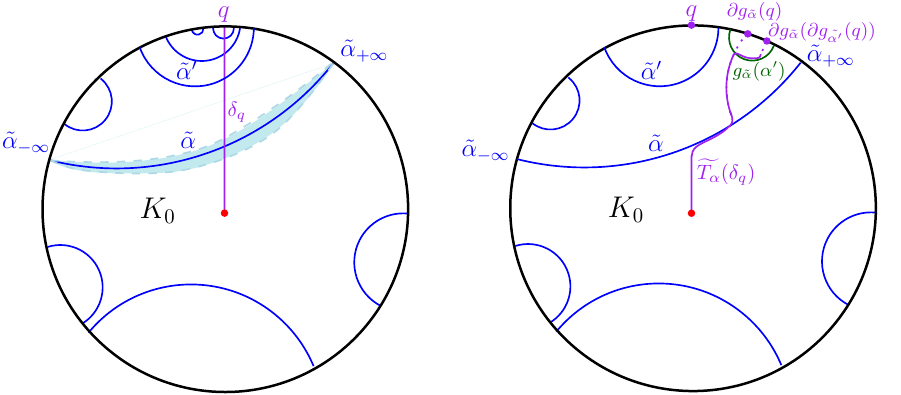}
      \caption{The action of $\widetilde{T_\alpha}$ on a geodesic arc $\delta_q$---two iterations shown. The
        blue arcs represent some lifts of $\alpha$.
        The shaded region on the left depicts the neighborhood of $\tilde{\alpha}$
        outside of which $\widetilde{T_{\alpha}}$ acts
        as a lift of the identity.}\label{fig:twist-inf}
    \end{figure}
 \end{proof}

\begin{proof}[Proof of Lemma \ref{lem:bounded}]
  Let $\pi:X \to S^2$ be a genus $g\geq 2$ nontrivial Lefschetz fibration with a section $s:S^2 \to X$, and fix
  a monodromy factorization
  \[ T_{c_r}  T_{c_{r-1}} \ldots T_{c_1} = 1 \in \Mod(\Sigma_g,p).\]
  Denote by $\widetilde{T_{c_i}}$ and $\partial T_{c_i}$ the maps defined in the proof
  of Lemma \ref{lem:twist-infty}. Abusing notation we will also call $\widetilde{T_{c_i}}$ the homeomorphism of
  $\overline{\HH^2}$.

  \medskip \noindent \emph{Computing self-intersection.} Take any point $q \in S^1$ and consider
  the path $\gamma_q$ given by joining the clockwise arcs
\[ q \to \partial T_{c_1}(q) \to \partial T_{c_2} \partial T_{c_1}(q) \to ... \to \partial T_{c_r} \ldots \partial T_{c_1}(q) = q.\]
Smith~\cite[Lemma 2.3]{smith} showed that the (counterclockwise)
  \emph{winding number} $\omega(\gamma_q)$ of $\gamma_q$ around $0$ is equal to the self-intersection $[s(S^2)]\cdot [s(S^2)]$.
  For convenience of the reader, we recall the argument.
  Let $D$ be a disk around $0$ disjoint from the support of all the $\widetilde{T_{c_i}}$.
  To relate $\omega(\gamma_q)$ to $[s(S^2)]\cdot [s(S^2)]$ we look at the action of $\prod \widetilde{T_{c_i}}$ on
  the radial segment $\delta(t):= tq$ for $t \in [\epsilon,1]$ so that
  $\epsilon q \in D$. Due to the behavior of $\widetilde{T_{c_i}}$ described in
  Lemma \ref{lem:twist-infty}, the path
  \[ \delta_q := t \mapsto \left(\prod \widetilde{T_{c_i}}\right) (\delta(t))\]
  is up to homotopy\footnote{To see this homotopy it is enough to analyze the action of $\widetilde{T_c}$ on a radial arc. For example
    $\widetilde{T_c}(\delta)$ is homotopic
    to the path first going clockwise to $\epsilon \partial T_c(q)$ within $\epsilon S^1$ and
  then proceeding radially towards $\partial T_c(q)$.} in the punctured disk (in fact in $\overline{\mathbb H^2 - D}$) given by a path that traces $\epsilon \gamma_q$ and then shoots the radial
  segment $\delta$ to $q$. In particular, $\omega(\gamma_q)$ is also the winding number of the path $\gamma$ given by radially projecting
  the segment $\delta_q$ onto
  the unit circle $\partial \HH^2$.
  On the other hand, recall (see e.g. Section \ref{subsec:monodromy}) that $[s(S^2)] \cdot [s(S^2)]$ is also equal to the winding number of the path
  traced by any point close enough to $p$ under an isotopy $\varphi_t$ with $\varphi_0 = \prod T_{c_i}$ and $\varphi_1 = \Id$ fixing $p$ and
  fixing setwise a disk around $p$.
  In turn, shrinking $D$ if needed, a lift of $\varphi_t$ induces\footnote{Note that since, by compactness, the lifts $\widetilde{\varphi_t}$ are uniformly bounded, they induce a continuous family of maps $\overline{\HH^2} \to \overline{\HH^2}$.} a homotopy between $\gamma$ and a (homeomorphic) lift of
  $t \mapsto \varphi_t(\pi_{\HH^2}(\epsilon q))$  fixing $0$ and so the claim follows. See Figure \ref{fig:paths-winding} for a schematic.

  \begin{figure}[h]
    \includegraphics[width = 0.35\textwidth]{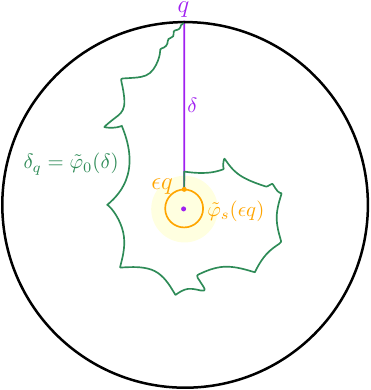}
    \caption{A schematic of the paths appearing in the computation of $[s(S^2)]\cdot [s(S^2)]$. The `unwinding' from $\delta_q \to \delta$ given by the homotopy $\tilde{\varphi}_s$ traces the loop $\tilde{\varphi}_s(\epsilon q)$. The disk $D$ is highlighted in yellow.}\label{fig:paths-winding}
  \end{figure}

  \medskip \noindent \emph{Bounding $[s(S^2)] \cdot [s(S^2)]$.} Recall that Smith~\cite[Prop. 3.5]{smith} and Stipsicz~\cite[Lemma 2.1]{stipsicz-indec} showed that $[s(S^2)] \cdot [s(S^2)] \leq -1$. It therefore suffices to find an appropriate lower bound for $[s(S^2)] \cdot [s(S^2)]$. By Lemma \ref{lem:twist-infty}, each $\partial T_{c_i}$ has fixed points in $S^1$ and contributes \emph{nonpositively} to $\omega(\gamma_q)$.
  Moreover, the presence of fixed points says that the contribution is strictly bigger than $-1$. Hence,
  \[ -r< \omega(\gamma_q) \leq -1 .\]
  The lemma now follows from the following identity
  \[ \chi(X) = 2(2-2g) + r . \qedhere\]
  \end{proof}

\subsection{Lattice points and volume}\label{sec:integer-points}
The goal of this subsection is to prove Lemma~\ref{lem:integer-point-counts}, which is purely lattice-theoretic. We thank Linus Setiabrata for explaining the following argument to us.
\begin{proof}[{Proof of Lemma~\ref{lem:integer-point-counts}}]
Consider $\Z^n$ as a lattice in $\R^n$ and consider the $\R$-bilinear extension $Q_\R: \R^n \times \R^n \to \R$ of $Q$. Because $Q$ is positive-definite, so is $Q_\R$. By Sylvester's law of inertia, $Q_\R$ defines a norm $\lVert x \rVert_Q := \sqrt{Q_\R(x,x)}$ on $\R^n$. In particular, the norm $\lVert \cdot \rVert_Q$ satisfies the triangle inequality.

For any $v \neq w \in \Z^n$, we have that $\lVert v - w \rVert_Q \geq 1$ because $Q_\R(v-w, v-w)$ is a positive integer. So for any $x \in \R^n$ and any $v \neq w \in \Z^n$, the triangle inequality for $\lVert \cdot \rVert_Q$ implies that
\[
  \lVert x - v \rVert_Q + \lVert x-w\rVert_Q \geq \lVert v-w \rVert_Q \geq 1.
\]
Hence $\lVert x-v \rVert_Q \geq \frac 12$ or $\lVert x - w \rVert_Q \geq \frac 12$ for all $x \in \R^n$, and
\begin{equation}\label{eqn:disjoint-cover}
B_{\frac 12}(v) \cap B_{\frac 12}(w) = \emptyset
\end{equation}
for all distinct $v \neq w \in \Z^n$, where $B_r(u)$ denotes the open ball $\{z \in \R^n : \lVert z - u \rVert_Q < r\}$ for all $u \in \R^n$ and all $r > 0$.

Our goal is to bound the cardinality of the set
\[
  S_{\sqrt R} := \{v \in \Z^n : \lVert v \rVert_Q \leq \sqrt R\}.
\]
By (\ref{eqn:disjoint-cover}), there is an open cover of $S_{\sqrt R}$ by $\# S_{\sqrt R}$-many disjoint balls
\[
  \bigsqcup_{v \in S_{\sqrt R}} B_{\frac 12}(v) \subseteq B_{\sqrt R + \frac 12}(0)
\]
where the inclusion in $B_{\sqrt R + \frac 12}(0)$ follows from the triangle inequality for $\lVert \cdot \rVert_Q$. Taking the Euclidean volume in $\R^n$ on both sides yields the inequality
\[
  (\# S_{\sqrt R}) \cdot \mathrm{vol}(B_{\frac 12}(0)) \leq \mathrm{vol}(B_{\sqrt R + \frac 12}(0)).
\]
Note that $B_{\sqrt R+\frac 12}(0)= (2\sqrt R + 1) B_{\frac 12}(0)$ is a $(2\sqrt R+1)$-dilate of the ball $B_{\frac 12}(0)$, and so $\mathrm{vol}(B_{\sqrt R + \frac 12}(0)) = (2\sqrt R + 1)^n \cdot \mathrm{vol}(B_{\frac 12}(0))$. In particular,
\[
  \# S_{\sqrt R} \leq \frac{\mathrm{vol}(B_{\sqrt R+\frac 12}(0))}{\mathrm{vol}(B_{\frac 12}(0))} = (2\sqrt R+ 1 )^n. \qedhere
\]
\end{proof}

\begin{rmk}
The integrality of the symmetric bilinear form $Q$ is only used in the proof of Lemma \ref{lem:integer-point-counts} to show (\ref{eqn:disjoint-cover}). Without integrality, (\ref{eqn:disjoint-cover}) can fail, and in fact there is no uniform bound for $\# S_{\sqrt R}$ only depending on $R$, $n$, or even certain invariants of $Q$ like $\det(Q)$, for general positive-definite, symmetric bilinear forms $\R^n \times \R^n \to \R$.
\end{rmk}


\section{Examples: Proof of Corollary \ref{cor:finite_sections_existence}}\label{sec:examples}
The goal of this section is to provide a proof of Corollary \ref{cor:finite_sections_existence}.
While Donaldson's result~\cite{donaldson} allows us to construct a fibration on a suitable blow-up
of any symplectic manifold $X$ with $b_2^+=1$, we do not have control on the genus of the fibration. Thus, to prove
Corollary \ref{cor:finite_sections_existence} we describe explicit families of examples.

\medskip \noindent \textbf{Example 1: Pencils on $\CP^2$.} Let $f_1,f_2 \in \C_{(d)}[x,y,z]$ be two homogeneous degree-$d$ polynomials.
Taking $f_1, f_2$ \emph{generic} induces a Lefschetz pencil $\pi_d:\CP^2 - \{b_1,\ldots,b_{d^2}\} \to \CP^1$
of genus $\binom{d-1}{2}$.
Blowing-up the basepoints of the pencil gives a (holomorphic) Lefschetz fibration on $\Bl_{\{b_1,\ldots,b_{d^2}\}}\CP^2$
of genus $\binom{d-1}{2}$. Since $\Bl_{\{b_1,\ldots,b_{d^2}\}}\CP^2$ is simply connected, applying Corollary \ref{cor:simply_connected} shows Corollary \ref{cor:pencils}.

\begin{figure}
  \includegraphics[width = 0.8\textwidth]{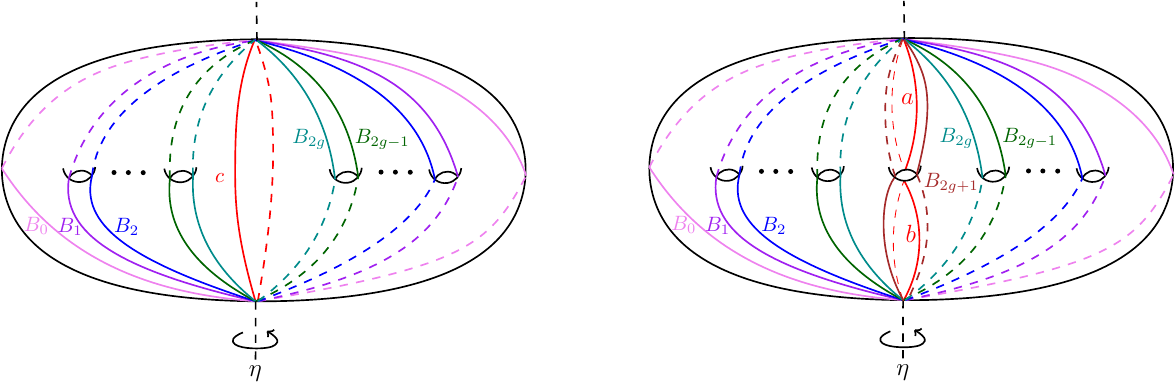}
  \caption{Vanishing cycles for the MCK fibrations.}
  \label{fig:eta}
  \end{figure}

\medskip \noindent \textbf{Example 2: The Matsumoto--Cadavid--Korkmaz Lefschetz fibrations.}
Consider the curves depicted in Figure \ref{fig:eta}. For each $h \geq 2$, there is an involution $\eta:\Sigma_h \to \Sigma_h$
such that
\[
  [\eta] = \begin{cases}
  T_{B_0} T_{B_1} \dots T_{B_{2g}} T_c \in \Mod(\Sigma_{2g}) & \text{ if } h = 2g \\
  T_{B_0} T_{B_1} \dots T_{B_{2g+1}} (T_aT_b)^2 \in \Mod(\Sigma_{2g+1}) & \text{ if } h = 2g+1.
  \end{cases}
\]
These factorizations were originally discovered by Matsumoto when $h=2$~\cite[Example B]{matsumoto},
and later generalized to
higher genus by Cadavid and Korkmaz~\cite{cadavid,korkmaz}. The Lefschetz fibrations corresponding to the positive factorization of $\eta^2$ are
called the Matsumoto--Cadavid--Korkmaz (MCK) fibrations~\cite{hamada}.
Korkmaz showed that the total spaces
of the MCK fibrations have $b_2^+= 1$~\cite[Section 5]{korkmaz}. In fact, applying a theorem of Liu\footnote{See e.g. \cite[Prop. 5.2]{LS2} for the computation in the even case. The same application of Liu's theorem~\cite[Theorem A]{liu}, coupled with the computations of \cite[Section 5]{korkmaz} can be used
to prove the odd case. Matsumoto~\cite[Example B]{matsumoto} shows that in fact for $g=1$ the result still holds in the even case.}~\cite[Theorem A]{liu} shows that
the total spaces are diffeomorphic
to $\Sigma_g \times S^2 \# 4\overline{\CP^2}$ for the case $h = 2g$ and $\Sigma_g \times S^2 \# 8 \overline{\CP^2}$ for the case
$h=2g+1$, whenever
$g\geq 2$.
Applying Theorem \ref{thm:finite_sections} to the MCK Lefschetz fibrations of genus $h \geq 2$ provides a proof of Corollary \ref{cor:finite_sections_existence}.

\medskip
Note that the above families of examples are induced from Lefschetz pencils. In particular, all are \emph{non-minimal}, i.e. contain embedded $(-1)$-spheres. In the remainder of this section
we describe some minimal examples.

\medskip \noindent \textbf{Minimal examples: Fiber sums of MCK.} A result of Usher shows that any fiber sum of two nontrivial Lefschetz fibrations is minimal~\cite{usher}. We now find Lefschetz fibrations with minimal total spaces by studying fiber sums of nontrivial Lefschetz fibrations.

Consider the even MCK fibration $\pi:M \to S^2$ of genus $2g$ and recall the involution $\eta \in \Diff^+(\Sigma_{2g})$ in Figure \ref{fig:eta} used in the construction of $\pi$. Throughout, let $V$ denote the subgroup
\[
  V = \Z\{[B_0], [B_1], \dots, [B_{2g}]\} \subset H_1(\Sigma_{2g}, \Z).
\]

\begin{lem}\label{lem:mck-sum}
For any diffeomorphism $\psi \in \Diff^+(\Sigma_{2g})$ such that
\[
  \psi_*(V) \cap V = 0,
\]
the twisted fiber sum $M \#_{F, \psi} M$ has $b_2^+(M \#_{F, \psi} M) = 1$.
\end{lem}
\begin{proof}
  Korkmaz~\cite[Section 5]{korkmaz} computes the following:
  \[ \sigma(M) = -4 ,\qquad \chi(M) = 8-4g, \qquad b_1(M) = 2g, \qquad b_2^+(M) = 1, \qquad b_2(M) = 6 .\]
  Since $\pi: M\to S^2$ admits a section~\cite{korkmaz, hamada}, we find that $V = \Z\{[B_0],\ldots,[B_{2g}],[c]\} \subset H_1(\Sigma_{2g},\Z)$ is of rank $2g$. Since $M \#_{F, \psi}M \to S^2$ also admits a section and has vanishing cycles
  \[
    B_0, \, B_1, \, \dots, \, B_{2g},\, c, \, \psi(B_0), \, \psi(B_1), \, \dots, \, \psi(B_{2g}), \, \psi(c),
  \]
  it has first homology
  \[
    H_1(M \#_{F, \psi}M, \Z) \cong \frac{H_1(\Sigma_{2g}, \Z)}{V\oplus \psi_*(V)}.
  \]
  Since $V \oplus \psi_*(V)$ has rank $4g$, this shows that $b_1(M \#_{F, \psi} M) = 0$.

  On the other hand, by Novikov additivity
  \[ \sigma(M\#_{F,\psi}M) = 2\sigma(M) = -8 .\]
  Similarly,
  \[ \chi(M\#_{F,\psi} M) = 2(\chi(M) - (2-4g)) = 2(8-4g) +8g-4 = 12.\]
  Now compute,
  \[2b_2^+(M\#_{F,\psi}M) = \chi(M\#_{F,\psi}M) - 2 + 2b_1(M\#_{F,\psi} M) +\sigma(M\#_{F,\psi}M) = 2 . \qedhere\]
\end{proof}

\begin{figure}[h]
  \includegraphics[width=0.4\textwidth]{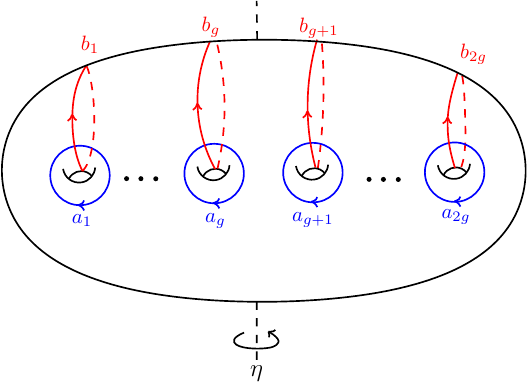}\qquad
  \includegraphics[width=0.4\textwidth]{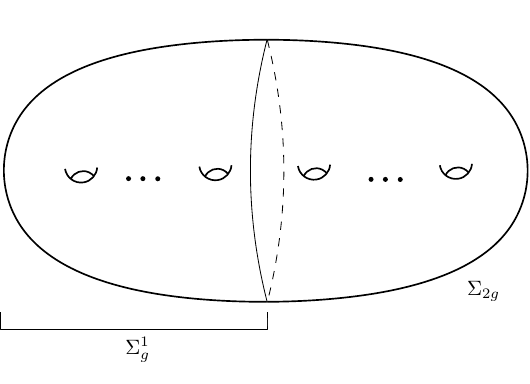}
  \caption{Left: Generators of $H_1(\Sigma_{2g},\Z)$. Right: The embedding $\Sigma_{g}^1 \hookrightarrow \Sigma_{2g}$.}
  \label{fig:generators}
\end{figure}

Below, we study explicit examples of diffeomorphisms $\psi \in \Diff^+(\Sigma_{2g})$ satisfying the assumptions of Lemma \ref{lem:mck-sum}. In what follows, we will use the fact that the subgroup $V\subset H_1(\Sigma_{2g}, \Z)$ is precisely the $(-1)$-eigenspace of the involution $\eta_*$, and so there is an equality of subgroups
\[
  V = \Z\{[a_i] - \eta_*([a_i]), \, [b_i] - \eta_*([b_i]) : 1 \leq i \leq g \}
\]
where $a_i, b_i$ are the oriented curves depicted in Figure \ref{fig:generators}.
\begin{example}\label{ex:mck-torsion}
Consider the embedding $\Sigma_g^1 \hookrightarrow \Sigma_{2g}$ shown in Figure \ref{fig:generators}. Consider any $\psi \in \Diff^+(\Sigma_{2g})$ with $\mathrm{supp}(\psi) \subset \Sigma_{g}^1$ acting by $(\psi|_{\Sigma_g^1})_* = -1$ on $H_1(\Sigma_g^1, \Z)$. Then
\[
  \psi_*([a_i] - \eta_*([a_i])) = -[a_i] - \eta_*([a_i]), \qquad \psi_*([b_i] - \eta_*([b_i])) = -[b_i] - \eta_*([b_i])
\]
for all $1 \leq i \leq g$, and so $\psi_*(V)$ is precisely the $(+1)$-eigenspace of the involution $\eta_*$. Since $\psi_*(V) \cap V = 0$, Lemma \ref{lem:mck-sum} applies and $b_2^+(M\#_{F, \psi}M) = 1$. Finally, Theorem \ref{thm:finite_sections} implies that $\mathcal S_{\pi \#_{F, \psi} \pi}$ is finite for the fiber sum $\pi \#_{F, \psi} \pi$ of two copies of the even MCK fibration, for this choice of $\psi$. Although $b_1(M \#_{F, \psi} M) = 0$, we point out that $H_1(M \#_{F, \psi} M, \Z)\neq 0$ is torsion in this case since $V \oplus \psi_*(V)$ is not all of $H_1(\Sigma_{2g}, \Z)$.
\end{example}

\begin{example}[{Knot surgered manifolds $E(1)_K$}]
Fintushel--Stern \cite{fintushel-stern1} introduced the \emph{knot surgery} operation, which often produces exotic pairs $M, M_K$ of $4$-manifolds, where $M_K$ is obtained from $M$ by replacing an open tubular neighborhood $\nu(T^2)$ of an embedded torus $T^2 \subseteq M$ of self-intersection $0$ with $(S^3 - \nu(K)) \times S^1$ using a suitable gluing map of the boundaries $T^3$ for some knot $K$ in $S^3$ with open tubular neighborhood $\nu(K) \subseteq S^3$. In the case that $K$ is a \emph{fibered} knot of genus $g$ and that $M = E(n)$, Fintushel--Stern \cite[Theorem 6.2]{fintushel-stern2} also studied a genus-$(2g + n -1)$ Lefschetz fibration $\pi_{K}: E(n)_K \to S^2$, whose monodromy was studied by Yun \cite[Theorem 2.11]{yun}. In the case of $n = 1$, Yun's monodromy factorization of $\pi_K: E(1)_K \to S^2$ realizes $E(1)_K$ as the twisted fiber sum of two copies of the even MCK fibration $M \#_{F, \Phi_K} M$ where $\Phi_K \in \Mod(\Sigma_{2g})$ is the image
\[
  \Phi_K = i(\varphi_K)
\]
of the monodromy $\varphi_K \in \Mod(\Sigma_{g}^1)$ of the knot $K$ under the map
\[
  i: \Mod(\Sigma_g^1) \hookrightarrow \Mod(\Sigma_{2g})
\]
induced by the inclusion $\Sigma_g^1 \hookrightarrow \Sigma_{2g}$ as shown in Figure \ref{fig:generators}.

For our purposes, it suffices to work only with Yun's monodromy factorization without invoking that the total space is diffeomorphic to $E(1)_K$. Note that
because $\varphi_K$ is the monodromy of a knot $K$,
\[
  \Z \cong H_1(S^3 - K, \Z) \cong H_1(M_{\varphi_K}, \Z) \cong \Z \oplus \frac{H_1(\Sigma_g^1, \Z)}{\mathrm{im}(1 - (\varphi_K)_*)}
\]
where the first isomorphism holds for every knot $K$ and $M_{\varphi_K}$ denotes the mapping torus of $\varphi_K \in \Mod(\Sigma_g^1)$. In particular,

\[ H_1(\Sigma_g^1, \Z)^{\langle \varphi_K \rangle} = \ker(1-(\varphi_K)_*) = 0.\]
Thus
\[
  V \cap (\Phi_K)_*(V) = 0,
\]
and Lemma \ref{lem:mck-sum} applies to show that $b_2^+(M \#_{F, \Phi_K} M) = 1$. Finally, Theorem \ref{thm:finite_sections} again implies that $\mathcal S_{\pi \#_{F, \Phi_K} \pi}$ is finite for this fiber sum $\pi \#_{F, \Phi_K} \pi$ of two copies of the even MCK fibration.

In contrast to Example \ref{ex:mck-torsion}, we can show that $H_1(M \#_{F, \Phi_K} M, \Z) = 0$ directly from the monodromy. First, note that $[a_i], [b_i] \in V \oplus (\Phi_K)_*(V)$ for all $1 \leq i \leq g$ because
\[
  [a_i] = [c_i] - (\varphi_K)*([c_i])
\]
for some $[c_1], \dots, [c_g] \in H_1(\Sigma_g^1, \Z) = \mathrm{im}(1 - (\varphi_K)_*)$, and
\[
  ([c_i] - \eta_*([c_i])) - (\Phi_K)_*([c_i] - \eta_*([c_i])) = [c_i] - (\varphi_K)_*([c_i]) = [a_i] \in V \oplus (\Phi_K)_*(V)
\]
for all $1 \leq i \leq g$. The same argument shows that $[b_i] \in V \oplus (\Phi_K)_*(V)$ for all $i$ as well. Therefore,
\[
  H_1(\Sigma_g^1,\Z) \subset V \oplus (\Phi_K)_*(V) \subset H_1(\Sigma_{2g}, \Z).
\]
Finally, we note that
\[
  H_1(\Sigma_g^1, \Z) \oplus V = H_1(\Sigma_{2g}, \Z),
\]
which then shows that
\[
  H_1(M \#_{F, \Phi_K} M, \Z) \cong \frac{H_1(\Sigma_{2g}, \Z)}{V \oplus (\Phi_K)_*(V)} = 0
\]
since $M \#_{F, \Phi_K} M \to S^2$ has a section.
\end{example}


\section{$b_2^+ > 1$: Proof of Corollary \ref{thm:explore_b2+}}\label{sec:closing}
In this section we use the results of \cite{LS-sections} to deduce Corollary \ref{thm:explore_b2+}.
For convenience of the reader we recall an abridged version of \cite[Theorem 2.1]{LS-sections} which is sufficient for our current purposes.

\begin{thm}[{cf. \cite[Example 3.2]{LS-sections}}]\label{thm:old} Let
  $\pi_i:M_i \to S^2$ for $i=1,2$
  be two genus $g \geq 2$ Lefschetz fibrations with sections $s_i:S^2 \to M_i$.
  Consider the fiber sum
  \[ \pi:=\pi_1\#_{F,\psi} \pi_2:M_1\#_{F,\psi} M_2 \to S^2\] with
  corresponding section $s:=s_1\#_{F,\psi}s_2$. Let
  \[ (T_{\ell_{r_1+ r_2}}\ldots T_{\ell_{r_1+1}})(T_{\ell_{r_1}}\ldots T_{\ell_1}) = 1 \in \Mod(\Sigma_{g,1}) \]
  be a monodromy factorization of the pair $(\pi,s)$, where
  \[ T_{\ell_{r_1}} \ldots T_{\ell_1} = T_{\ell_{r_2+r_1}} \ldots T_{\ell_{r_1+1}} = 1 \in \Mod(\Sigma_{g,1}) \]
  are factorizations of $(\pi_1,s_1)$ and $(\pi_2,s_2)$ respectively.
  If there exists a nonseparating simple closed curve $\delta$ in $\Sigma_{g,1}$ such that
  \[ [\delta] \in \Z\{[\ell_{r_1}] ,\ldots, [\ell_1]\} \cap \Z\{[\ell_{r_1+r_2}], \ldots,[\ell_{r_1 + 1}]\} \subseteq H_1(\Sigma_g,\Z)\]
  then $\Ss_\pi$ is infinite.
\end{thm}

\begin{rmk}[{No torsion in $H_{1}(M_i, \Z)$}]\label{rmk:no-torsion} Note that since any primitive element in $H_1(\Sigma_g,\Z)$ has a simple representative, if $H_{1}(M_{1},\Z)$ and $H_{1}(M_{2},\Z)$ are
torsion-free, the last condition is equivalent to
  \[ V:= \Z\{[\ell_{r_1}] ,\ldots, [\ell_1]\} \cap \Z\{[\ell_{r_1+r_2}], \ldots,[\ell_{r_1 + 1}]\} \not= 0. \]
  Indeed, since both $\pi_{i}$ admit sections, $V$ is the intersection of kernels of the inclusion $j^{i}_{*}:H_1(\Sigma_{g},\Z) \to H_{1}(M_{i},\Z)$ for both $i=1,2$. In particular, $H_1(\Sigma_g,\Z)/V \hookrightarrow H_1(M_1,\Z) \oplus H_1(M_2,\Z)$ which is by assumption torsion-free.
\end{rmk}
  \begin{rmk}[On the nontriviality of $V$]\label{rmk:extension-old}
  In general, the nontriviality of $V$ only guarantees that it contains some multiple $n\delta$ of a primitive curve $\delta$. The ideas employed in the proof of \cite[Theorem 2.1]{LS-sections} extend to handle this case. In the following we sketch the details. The only modification happens in the statement and proof of \cite[Lemma 4.2]{LS-sections}. Now instead of considering a single cylinder induced by $\delta$, one has to consider $n$ parallel cylinders. By the assumption on $n\delta \in V$, it follows in the same way as in the primitive case that we can complete these cylinders (preserving the orientation) to a class  $[T] \in H_{2}(M,\Z)$. The statement of \cite[Lemma 4.2]{LS-sections} now changes to
  \[ Q_{M}([s_{k}(S^{2})]-[s_{0}(S^{2})],[T]) = nk.\]
\end{rmk}

\begin{proof}[Proof of Corollary~\ref{thm:explore_b2+}] Item (\ref{item:cor3-3}) already appears in \cite[Corollary 1.4]{LS-sections}, so we focus on last two items.
  Let
  \[ (\pi:X \to S^2 ,s:S^2 \to X) = (\pi_1\#_{F,\psi}\pi_2:M\#_{F,\psi}N \to S^2,s_1\#_{F,\psi}s_2:S^2 \to M\#_{F,\psi}N)\] be a decomposable pair.
Let $b$ be a common regular point of $\pi_{1}$ and $\pi_{2}$. Fix an identification $\Phi_{b}:(\Sigma_{g},p) \to (\pi^{-1}(b), s(b))$
so that in the notation of Theorem~\ref{thm:old}, we have that $\{ \ell_{r_1},\ldots,\ell_{1}\}$ is
  a set of vanishing cycles for $\pi_1$ and similarly $\{\ell_{r_2+r_1},\ldots,\ell_{r_1+1}\}$
  is a set of vanishing cycles for $\pi_2$.

  Define
  \[ V_M := \Z\{ [\ell_{r_1}],\ldots,[\ell_{1}]\} \subseteq H_1(\Sigma_g,\Z), \qquad V_N := \Z\{ [\ell_{r_1+ r_2}],\ldots,[\ell_{r_1+1}]\} \subseteq H_1(\Sigma_g,\Z).\]
  Note that because $\pi_1$ and $\pi_2$ have sections,
  \[ b_1(M) = 2g - \rank(V_M)  , \qquad b_1(N) = 2g- \rank(V_N) .\]

  \medskip \noindent \emph{Proof of (\ref{item:cor3-2}).}
  If $b_1(M)  + b_1(N) < 2g$ then $\rank(V_M)+\rank(V_N) > \rank(H_1(\Sigma_g, \Z))$, and we find that $V_M \cap V_N \neq 0$. Item (\ref{item:cor3-2}) follows from Remark \ref{rmk:no-torsion} and Theorem \ref{thm:old}.

  \medskip \noindent \emph{Proof of (\ref{item:cor3-1}).} We will prove the contrapositive by showing that if $\Ss_\pi$ is finite then $b_2^+(M) > 1$ or $b_2^+(N) > 1$. If $\Ss_\pi$ is finite then Theorem \ref{thm:old} and Remark \ref{rmk:no-torsion} imply that $V_M \cap V_N = 0$. Thus
  \[ b_1(X) = 2g - \rank(V_M) - \rank(V_N) = b_1(M) + b_1(N) - 2g.\]
  On the other hand, by Novikov additivity, the signature of $X$ denoted $\sigma(X)$ is given by
  \[ \sigma(X) = \sigma(M) + \sigma(N) .\]
  Finally, denote by $n_\pi$ the number of singular fibers of $\pi$ (and do the same for $\pi_i$). Then,
  since $n_\pi = n_{\pi_1} + n_{\pi_2}$, the Euler characteristic $\chi(X)$ satisfies
  \[ \chi(X) = 2(2-2g) + n_\pi = 2(2-2g) + n_{\pi_1} + n_{\pi_2} = \chi(M) + \chi(N) - 2(2-2g). \]

  Combining these identities,
  \begin{equation*}
    \begin{aligned}
  \chi(M) + \chi(N) - 2(2-2g) &= \chi(X) \\ &= 2 - 2b_1(X) + 2b_2^+(X) - \sigma(X) \\ &=
  2 - 2b_1(M) - 2b_1(N) + 4g + 2b_2^+(X) - \sigma(M) - \sigma(N) \\
  &= \chi(M) - 2b_2^+(M) + \chi(N) - 2b_2^+(N) + 4g - 2 + 2b_2^+(X).
\end{aligned}
\end{equation*}
Hence
\[
  b_2^+(X) = b_2^+(M) + b_2^+(N) - 1, \]
which shows that $b_2^+(M) > 1$ or $b_2^+(N) > 1$ because $b_2^+(X) > 1$. The claim follows.
\end{proof}


\section{Isotopies of sections}\label{sec:isotopies}
In this section we study the problem of distinguishing isotopy classes of smooth sections
$s:S^2 \to X$ of a fixed genus $g\geq 2$ Lefschetz fibration $\pi:X \to S^2$. In particular,
we give the proof of Proposition \ref{prop:infty-section-isotopic}. Recall
that we call two sections $s_1,s_2$ \emph{section-isotopic} (s-isotopic) if
there exists an isotopy $s_t:S^2 \to X$ between $s_1$ and $s_2$
such that $s_t$ is a section at each $t$. A standard use of isotopy extension\footnote{Observe that $s_{t}(S^{2})$ is contained in the complement of the critical points $K$ of $\pi:X \to S^{2}$ because $s_t$ is a smooth section for all $t$. Furthermore, let $Y_{t}(s_{t}(p)):= \partial_{t}s_{t}(p) \in TF := \ker(D\pi|_{X-K})$. Then, the fact that $\pi$ is a submersion on $X -K$ implies
  that the time-varying vector-field $Y_{t}$ has an extension $Y'_{t}$ to $X$ so that $Y'_{t} \in TF$. The isotopy $f_t$ is the flow of $Y_t'$.} shows the following.
\begin{lem}\label{lem:isotopy-extn}
  Let $s_1,s_2:S^2 \to X$ be two s-isotopic sections of $\pi:X \to S^2$. There exists an isotopy
  $f_t:X \to X$ such that $f_0 = \Id$ and $f_1(s_1) = s_2$. Moreover
  $\pi \circ f_t = \pi$ for each $t$.
\end{lem}

\noindent \textbf{Comparing monodromy factorizations.}
Throughout, let $s_1, s_2: S^2 \to X$ be two s-isotopic sections of $\pi: X \to S^2$. Let $q_1,\ldots,q_r$ be the critical values of $\pi$. Fix an identification \[ \Phi_b:\Sigma_g \to \pi^{-1}(b)\]
to a regular fiber, and a set of Hurwitz generators
$\gamma_1,\ldots, \gamma_r$ for $\pi_1(S^2 - \{q_1,\ldots,q_r\},b)$.
Fix a point $p \in \Sigma_g$ and for $i=1,2$ let $\delta_i:\Sigma_g \to \Sigma_g$ be diffeomorphisms, isotopic to the identity, so that $\Phi_b(\delta^{-1}_i(p)) = s_i(b)$.
Then each section $s_1,s_2:S^2 \to X$
determines a monodromy representation
\[ \rho_{(\pi,s_i)} :\pi_1(S^2 - \{q_1,\ldots, q_r\},b) \to \Mod(\Sigma_g,p). \]
Indeed,
each section gives a representation to $\Mod(\Sigma_g, p_i)$ where $\Phi_b(p_i) = s_i(b)$. We then map both representations
to $\Mod(\Sigma_g,p)$ by conjugating with the \emph{fixed} maps $\delta_i$ (different choices
of $\delta_i$ differ by conjugation by a point-push element along an element of $\pi_1(\Sigma_g,p)$).
With respect to this chosen set of generators and identification we relate the monodromy representations $\rho_{(\pi, s_1)}$ and $\rho_{(\pi, s_2)}$.
\begin{lem}\label{lemma:push-conj}
Let $s_1, s_2: S^2 \to X$ be two s-isotopic sections of $\pi: X \to S^2$. There exists $\gamma \in \pi_1(\Sigma_g, p)$ such that the monodromy representations $\rho_{(\pi,s_1)}$ and $\rho_{(\pi,s_2)}$ differ by conjugation by the point-push element $P_\gamma$, i.e. that for all $\delta \in \pi_1(S^2 - \{q_1, \dots, q_r\}, b)$,
\[
  \rho_{(\pi,s_1)}(\delta) = P_\gamma \rho_{(\pi,s_2)}(\delta) P_\gamma^{-1}.
\]

\end{lem}

\begin{proof}
  Let $f_t: X \to X$ be an isotopy obtained from Lemma \ref{lem:isotopy-extn}. Consider the isotopy
  \[
    \Psi_t:= (\delta_2 \circ \Phi^{-1}_b) \circ f_t|_b \circ (\Phi_b \circ \delta_1^{-1}) \in \Diff^+(\Sigma_g).
  \]
  Over any path $\alpha:[0,1] \to S^2- \{q_1,\ldots,q_r\}$, a trivialization for $(\pi,s_2)$ is induced by one from $(\pi,s_1)$ via the map $f_1$.
  Then, tracing down definitions (see e.g. Section \ref{subsec:monodromy})
  it follows that the representations differ by conjugation by  $[\Psi_1] \in \Mod(\Sigma_g,p)$.
  Finally, observe that $\Psi_t$ is an isotopy between $\Psi_1$ and
  $\delta_2\circ \delta_1^{-1}$ which is isotopic to $\Id$. The claim follows by the Birman exact sequence.
\end{proof}

With \Cref{lemma:push-conj} at hand, we are now ready to tackle Proposition \ref{prop:infty-section-isotopic}.

\begin{proof}[Proof of Proposition \ref{prop:infty-section-isotopic}] Let
  \[ (\pi:X \to S^2,s:S^2 \to X) = (\pi_1\#_{F,\psi}\pi_2:M\#_{F,\psi}N  \to S^2,s_1\#_{F,\psi}s_2:S^2\to M\#_{F,\psi}N)\]
  be a decomposable pair. We proceed as in the proof of~\cite[Prop. 7.7]{LS-sections}.
  Fix an identification $\Phi_b:(\Sigma_g,p) \to (\pi^{-1}(b),s(b))$ and a set of Hurwitz generators
  so that the monodromy factorization
  \[ T_{\ell_{r_1+r_2}} \ldots T_{\ell_{r_1 + 1}} T_{\ell_{r_1}} \ldots T_{\ell_1} = 1 \in \Mod(\Sigma_g,1)\]
  of $(\pi,s)$ satisfies that
  \[ T_{\ell_{r_1}}\ldots T_{\ell_1} = 1 \in \Mod(\Sigma_g,p) \]
  is a monodromy factorization for $(\pi_1,s_1)$ and
  \[ T_{\ell_{r_1+r_2}} \ldots T_{\ell_{r_1 + 1}} = 1 \in \Mod(\Sigma_g,p)\]
  is a monodromy factorization for $(\pi_2,s_2)$.
  By results of Smith ~\cite[Theorem 5.8]{abkp} and Stipsicz~\cite[Theorem 1.3]{stipsicz-vanishing-cycles} any nontrivial Lefschetz fibration has at least one nonseparating vanishing cycle, so by
  applying a sequence of Hurwitz moves we can assume that $\ell_1$ is nonseparating.
  Now let $\gamma$ be a simple closed curve
  intersecting $\ell_1$ \emph{transversely exactly once}.
  Define the twisted sections $s_k:S^2 \to X$
  corresponding to the monodromy factorizations (with respect to \emph{the same set of Hurwitz generators and identification}):
  \[ T_{\ell_{r_1+r_2}} \ldots T_{\ell_{r_1 + 1}} T_{P_{\gamma}^k(\ell_{r_1})}\ldots T_{P_{\gamma}^k(\ell_1)} = 1 \in \Mod(\Sigma_g,p).\]

  We claim that $\{s_k:S^2 \to X\}$ for $k\geq 1$ are pairwise \emph{not} s-isotopic.
  To this end, suppose that $s_{k_1},s_{k_2}$  \emph{are} s-isotopic. Lemma \ref{lemma:push-conj}
  then shows that there is a
  loop $\gamma'$ so that there is an equality of positive factorizations
  \[ T_{\ell_{r_1+r_2}} \ldots T_{\ell_{r_1 + 1}}  T_{P_{\gamma}^{k_1}(\ell_{r_1})} \ldots T_{P_{\gamma}^{k_1}(\ell_1)} =
    T_{P_{\gamma'}(\ell_{r_1+r_2})} \ldots T_{P_{\gamma'}(\ell_{r_1 + 1})}  T_{P_{\gamma'}(P_{\gamma}^{k_2}(\ell_{r_1}))} \ldots T_{P_{\gamma'}(P_{\gamma}^{k_2}(\ell_1))}\]

  But then $P_{\gamma'}$ fixes the isotopy class of each $\ell_i$ for $i > r_1$.
  The set of vanishing cycles of a Lefschetz fibration \emph{fills} the surface~\cite[Corollary 4.3]{smith},
  and  so  $P_{\gamma'}^n = 1$ for some $n \in \Z$.
  On the other hand $\pi_1(\Sigma_g,p)$ is \emph{torsion-free} and thus it follows that $\gamma'$ is trivial. Therefore, $P_{\gamma^{k_2}}(\ell_1) = P_{\gamma^{k_1}}(\ell_1)$ as isotopy classes of curves in $\Sigma_{g,1}$. This implies that $k_1 = k_2$ because the geometric intersection number $i(P_{\gamma}^k(\ell_1),\ell_1)$ satisfies
  \[
    i(P_{\gamma^k}(\ell_1), \ell_1) = 2k - 2
  \]
  for any $k \geq 1$. For a proof see ~\cite[Proof of Prop. 7.7 and Figure 8]{LS-sections}.
  \end{proof}

  \begin{rmk}
    The sections $s_k:S^2 \to X$ considered in the proof of Proposition \ref{prop:infty-section-isotopic} were explicitly constructed
    and studied in more detail in \cite[Example 3.3]{LS-sections}.
  \end{rmk}


\bibliographystyle{alphaurl}
\bibliography{biblio}

\end{document}